\documentclass[11pt]{article}
\usepackage[a4paper,margin=1in]{geometry}
\usepackage{amsmath,amssymb,amsthm,natbib,hyperref}
\hypersetup{colorlinks=true,citecolor=blue,linkcolor=black,urlcolor=blue}
\newtheorem{theorem}{Theorem}
\newtheorem{lemma}[theorem]{Lemma}
\newtheorem{proposition}[theorem]{Proposition}

\newcommand{\Pp}{\mathbb P}
\newcommand{\E}{\mathbb E}
\newcommand{\st}{\leq_{\rm st}}
\title{A Counterexample to the Majorization Conjecture for Absolute Stable Distributions}
\author{Mart\'in Egozcue \\ \texttt{egozcuemj@gmail.com} \and John H. Elton \\ \texttt{elton@math.gatech.edu}}
\date{November 30, 2026 \\ \small Preprint -- not peer reviewed}
\begin{document}
\maketitle
\begin{abstract}
We examine a conjecture of \citet*{chen} concerning the usual stochastic ordering of weighted sums of independent absolute stable random variables. We show that the conjecture fails even for the standard strictly stable laws considered by the authors: a sequence of stable laws approaching a shifted Cauchy law transfers a strict reversal of the proposed ordering. The reversal is established analytically through a first-order tail calculation and also disproves inverted concavity for these laws. Counterexamples exist with stability indices arbitrarily close to one; a numerical illustration is provided for $\alpha=0.99$. On the positive side, we establish inverted concavity for symmetric stable laws with index at most one, for arbitrary skewness when the index is at most one half, and for an explicit additional region of the parameter space. We also show that refining portfolio weights increases weighted sums in usual stochastic order for strictly stable laws with index below one, even when general majorization does not.
\end{abstract}
\noindent\textbf{Keywords:} majorization; stochastic order; stable distributions; inverted concavity; Cauchy distribution.\\
\textbf{MSC 2020:} 60E15, 60E07.\\
\textbf{JEL classification:} C02, C46, D81, G11.

\medskip
\noindent\textbf{AI disclosure.} ChatGPT (OpenAI) was used to assist with mathematical exploration, Lean 4 formalization, and manuscript preparation; Claude (Anthropic) was used for an additional review and numerical checks. The scope and limitations of the formal verification are described below.
\section{Introduction}
\citet{chen} establish a sufficient condition for the usual stochastic ordering of weighted sums of iid infinite-mean risks. Their condition, inverted concavity, applies to a range of heavy-tailed distributions. In Section 4 (p.~13), they conjecture that absolute stable laws with stability index at most one satisfy (SD). In Section 5 (p.~15), they also ask whether absolute stable laws with index at most one are inverted concave. We provide a negative answer to both questions, even within the standard stable family $S_\alpha(1,\beta,0)$ considered in their Section 4. Indeed, their Theorem 1 implies that failure of (SD) entails failure of inverted concavity. We also establish inverted concavity for several subclasses.

For nonnegative weight vectors $a,b$ with equal sums, write $a\succeq_M b$ if the sums of the $k$ largest coordinates of $a$ are at least those of $b$ for every $k$. A nonnegative random variable $Y$ satisfies (SD) if, for independent copies $Y_i$,
\begin{equation}\label{sd}
 a\succeq_M b\quad\Longrightarrow\quad \sum_i a_iY_i\st\sum_i b_iY_i.
\end{equation}
Here $\st$ denotes first-order stochastic dominance (usual stochastic order): $U\st V$ means $\Pp(U\le t)\ge\Pp(V\le t)$ for every real $t$. We use the zero-location stable law $S_\alpha(1,\beta,0)$ with characteristic function, for $0<\alpha<1$,
\begin{equation}\label{cf}
 \exp\{-|t|^\alpha[1-i\beta\operatorname{sgn}(t)\tan(\pi\alpha/2)]\},\qquad |\beta|\le1.
\end{equation}
This is exactly the parametrization used by \citet{chen}; for $0<\alpha<1$ these zero-location laws are strictly stable. At $\alpha=1$ we consider only the symmetric standard Cauchy law. The question for skewed index-one laws remains open here.

\section{An analytic counterexample}
Let $C_1,C_2$ be independent standard Cauchy variables and put $D_{m,i}=|1+C_i/m|$ for $m>0$.
\begin{lemma}\label{tail}
Let $0<w<1$ and $0<d<\min(w,1-w)$. Then
\begin{equation}\label{lim}
\lim_{m\to\infty}\pi m\Pp\{wD_{m,1}+(1-w)D_{m,2}\le1-d\}
=\frac1d-\frac{w}{2w-d}-\frac{1-w}{2(1-w)-d}.
\end{equation}
\end{lemma}
\begin{proof}
Write $Z_i=C_i/m$. The event on the left of \eqref{lim} can then be written as
\[
 E_m=\{w|1+Z_1|+(1-w)|1+Z_2|\le 1-d\}.
\]
Fix $0<\epsilon<d$ with $d+\epsilon<\min(w,1-w)$. If both $|Z_i|\le\epsilon$, the weighted sum is at least $1-\epsilon>1-d$. Thus $E_m$ is the disjoint union of
\[
 A_m=E_m\cap\{|Z_2|\le\epsilon\},\quad B_m=E_m\cap\{|Z_1|\le\epsilon\},\quad
 R_m=E_m\cap\{|Z_1|>\epsilon,|Z_2|>\epsilon\}.
\]
For fixed $\epsilon$, the Cauchy tail bound gives
\[
 \Pp(|Z_i|>\epsilon)=\frac2\pi\int_{m\epsilon}^\infty\frac{dx}{1+x^2}
 \le\frac{2}{\pi m\epsilon}.
\]
Independence implies $\Pp(R_m)\le4/(\pi^2m^2\epsilon^2)$, so $\pi m\Pp(R_m)\to0$.

On $|Z_2|\le\epsilon$, the quantity $|1+Z_2|$ lies between $1-\epsilon$ and $1+\epsilon$. Subtracting its weighted contribution from $1-d$ and dividing by $w$ shows that $|1+Z_1|\le1-r_+/w$ is sufficient for $E_m$, while $|1+Z_1|\le1-r_-/w$ is necessary, where $r_\pm=d\pm(1-w)\epsilon$. Both parameters belong to $(0,w)$. For $0<r<w$, define
\[
 I_w(r)=[-2+r/w,-r/w].
\]
Solving the absolute-value inequality gives $|1+z|\le1-r/w$ if and only if $z\in I_w(r)$. Hence, by independence,
\begin{align*}
 \Pp(Z_1\in I_w(r_+))\Pp(|Z_2|\le\epsilon)&\le\Pp(A_m)\\
 &\le\Pp(Z_1\in I_w(r_-))\Pp(|Z_2|\le\epsilon).
\end{align*}
The density of $Z_1$ is $m/[\pi(1+m^2z^2)]$. Since $I_w(r)$ is bounded away from zero, the integrand below is dominated on $I_w(r)$ by the integrable function $z^{-2}$. Dominated convergence yields
\begin{align*}
 \lim_{m\to\infty}\pi m\Pp(Z_1\in I_w(r))
 &=\lim_{m\to\infty}\int_{I_w(r)}\frac{m^2}{1+m^2z^2}\,dz\\
 &=\int_{-2+r/w}^{-r/w}z^{-2}\,dz
 =\frac wr-\frac{w}{2w-r}=:J(w,r).
\end{align*}
Because $\Pp(|Z_2|\le\epsilon)\to1$, the lower and upper limits of $\pi m\Pp(A_m)$ are bounded below by $J(w,r_+)$ and above by $J(w,r_-)$, respectively. Interchanging the two coordinates gives the analogous bounds for $B_m$, with $w$ replaced by $1-w$. Adding the bounds and using the vanishing contribution of $R_m$ gives
\begin{align*}
 J(w,d+(1-w)\epsilon)+J(1-w,d+w\epsilon)
 &\le\liminf_{m\to\infty}\pi m\Pp(E_m)\\
 &\le\limsup_{m\to\infty}\pi m\Pp(E_m)\\
 &\le J(w,d-(1-w)\epsilon)+J(1-w,d-w\epsilon).
\end{align*}
Now let $\epsilon\downarrow0$. Continuity of $J$ makes the two bounds coincide at $J(w,d)+J(1-w,d)$, which simplifies to the right-hand side of \eqref{lim}.
\end{proof}
\begin{theorem}\label{counter}
For all sufficiently large $m$, the law of $|C+m|$ fails (SD). In particular, the weights $(1/4,3/4)$ and $(1/2,1/2)$ give a strict reversal at threshold $4m/5$.
\end{theorem}
\begin{proof}
Let $a=(1/2,1/2)$ and $b=(1/4,3/4)$, both in increasing order. Since $a_1>b_1$ and the total weights agree, Definition 1(ii) of \citet{chen} gives $a\preceq b$ in their notation (equivalently $b\succeq_M a$ in ours). Thus (SD) requires $\sum_i b_iD_{m,i}\st\sum_i a_iD_{m,i}$. In particular, the CDF of the sum with weights $b$ must be at least that with weights $a$ at every threshold.

Apply Lemma \ref{tail} with $d=1/5$. For $w=1/4$ the limit is $5-5/6-15/26=140/39$; for $w=1/2$ it is $5-5/4=15/4$. Consequently,
\[
 \lim_{m\to\infty}\pi m\left[\Pp\left(\sum_i b_iD_{m,i}\le4/5\right)-\Pp\left(\sum_i a_iD_{m,i}\le4/5\right)\right]
 =-\frac{25}{156}<0.
\]
By the definition of a limit, the bracket is strictly negative for every sufficiently large $m$ (since $\pi m>0$). This contradicts the required CDF inequality at a single threshold. Multiplication by $m$ gives the same reversal for independent copies of $|C+m|$ at $4m/5$.
\end{proof}
\begin{theorem}\label{stable}
There exists $m>0$ and $\alpha_0<1$ such that for every $\alpha\in(\alpha_0,1)$ the absolute value of $S_\alpha(1,m\cot(\pi\alpha/2),0)$ fails (SD). In particular, counterexamples exist with arbitrarily small positive skewness.
\end{theorem}
\begin{proof}
Fix $m$ as in Theorem \ref{counter}. For $\alpha$ sufficiently close to one, $\beta_\alpha=m\cot(\pi\alpha/2)$ belongs to $(0,1]$. Substitution in \eqref{cf} gives the characteristic function $\exp\{-|t|^\alpha(1-im\operatorname{sgn}(t))\}$, which converges pointwise to $\exp(-|t|+imt)$. By the continuity theorem, $X_\alpha\Rightarrow C+m$. Independent pairs converge jointly, and their weighted sums of absolute values converge by the continuous mapping theorem. The limiting sums have continuous distributions, since $|C+m|$ has a density and the weights are positive. Consequently the CDF with weights $b=(1/4,3/4)$ minus that with weights $a=(1/2,1/2)$ at $4m/5$ converges to the strictly negative difference of Theorem \ref{counter}. It remains negative for all $\alpha<1$ sufficiently close to one. Since $\beta_\alpha=m\cot(\pi\alpha/2)\to0$ for fixed $m$, the last assertion follows.
\end{proof}
Alternatively, the transfer follows directly from Proposition 1(iv) of \citet{chen}: if $|X_\alpha|$ satisfied (SD) for a sequence $\alpha_k\uparrow1$, then its weak limit $|C+m|$ would satisfy (SD), contradicting Theorem~\ref{counter}.

\paragraph{Numerical illustration.} Set $m=20$, $\alpha=0.99$ and $\beta=20\cot(0.99\pi/2)\approx0.3141851065$. For independent copies $X_1,X_2$ of this standard law, numerical Fourier inversion gives
\[
\begin{array}{lc}
 w & \Pp(w|X_1|+(1-w)|X_2|\le16)\\ \hline
 1/4 & 0.03631531\\
 1/2 & 0.03692327
\end{array}
\]
For reproducibility, the folded density is computed as
\[
 h(x)=\frac{2}{\pi}\int_0^\infty e^{-t^\alpha}\cos(mt^\alpha)\cos(tx)\,dt,
\]
and, writing $H(x)=\int_0^x h(y)\,dy$, the CDF is evaluated as
$\int_0^{16/w} h(x)H((16-wx)/(1-w))\,dx$.
Composite Simpson quadrature on $[0,45]$ with 8001 and 16001 Fourier nodes, and 2001 and 4001 spatial nodes on $[0,64]$, respectively, with cubic spline interpolation and integration of the folded density, gives differences of approximately $0.00060792$ and $0.00060795$. These are numerical approximations, not certified interval bounds; the analytic proof does not depend on them.

\section{Positive results}
Following Definition 2 of \citet{chen}, for a nonnegative law with essential infimum zero, inverted concavity means that $u\mapsto\Pp(Y>1/u)$ is concave on $(0,\infty)$. By Theorem 1 of \citet{chen}, this implies (SD). For a differentiable distribution with density $f$, the derivative of the inverted survival function is $u^{-2} f(1/u)$, so, as in Proposition 2 of \citet{chen}, inverted concavity is equivalent to $x^2 f(x)$ being nondecreasing. Positive independent scale mixtures preserve inverted concavity by conditioning, because a positive dilation of the argument preserves concavity.
\begin{theorem}
Every symmetric zero-location stable law with index $0<\alpha\le1$ has an inverted-concave absolute value.
\end{theorem}
\begin{proof}
It suffices to consider unit scale, since positive scaling preserves inverted concavity. Let $T$ have the positive stable Laplace transform $\E e^{-sT}=e^{-s^\alpha}$ for $s\ge0$ (take $T=1$ if $\alpha=1$), independent of a standard Cauchy $C$. For $\alpha<1$, $\Pp(T=0)=\lim_{s\to\infty}\E e^{-sT}=0$. Conditioning on $T$ gives
\[
 \E e^{itTC}=\E[\E(e^{itTC}\mid T)]=\E e^{-T|t|}=e^{-|t|^\alpha}.
\]
Uniqueness of characteristic functions identifies $TC$ with the symmetric standard stable law. For fixed $s>0$, the Cauchy CDF gives
\[
 g_s(u)=\Pp(s|C|>1/u)=\frac2\pi\arctan(su),\qquad
 g_s''(u)=-\frac{4s^3u}{\pi(1+s^2u^2)^2}\le0.
\]
Thus $g_s$ is concave. For any $u,v>0$ and $\lambda\in[0,1]$, apply the concavity inequality pointwise at $s=T$ and take expectations. This proves concavity of $\Pp(T|C|>1/u)=\E g_T(u)$ without differentiating under an expectation. For every $x>0$, the conditional probability $\Pp(T|C|<x\mid T)$ is positive almost surely; its expectation is positive, proving essential infimum zero.
\end{proof}
\begin{theorem}
For $0<\alpha\le1/2$ and every $|\beta|\le1$, the absolute value of the stable law \eqref{cf} is inverted concave.
\end{theorem}
\begin{proof}
We use the Chambers--Mallows--Stuck representation \citep{cms,weron} in the zero-location parametrization \eqref{cf}. For clarity, for $0<\alpha<1$ put
\[
 q=\beta\tan(\pi\alpha/2),\quad \theta=\alpha^{-1}\arctan q,
 \quad S=(1+q^2)^{1/(2\alpha)}.
\]
If $U$ is uniform on $(-\pi/2,\pi/2)$ and $W$ is independent exponential of mean one, the representation is
\[
 X\overset d= S\frac{\sin(\alpha(U+\theta))}{(\cos U)^{1/\alpha}}
 \left(\frac{\cos(U-\alpha(U+\theta))}{W}\right)^{(1-\alpha)/\alpha}.
\]
Here $|\alpha\theta|\le\pi\alpha/2$, so the cosine in the numerator is positive for interior $U$, since $|(1-\alpha)U-\alpha\theta|<\pi/2$. The denominator is also positive. Thus $|X|\overset d=BW^{-1/k}$, where $B$ is the absolute value of the factor depending only on $U$, finite almost surely, and $k=\alpha/(1-\alpha)$. In particular $B$ and $W$ are independent.

For $b>0$ and $u>0$, conditioning on $B=b$ gives
\[
 \Pp(bW^{-1/k}>1/u)=\Pp(W<(bu)^k)=1-e^{-(bu)^k}=:g_b(u).
\]
For $b=0$ this probability is identically zero. For $b>0$, differentiation yields
\[
 g_b''(u)=kb^ku^{k-2}e^{-(bu)^k}[k-1-k(bu)^k].
\]
Since $0<\alpha\le1/2$ is equivalent to $0<k\le1$, this derivative is nonpositive. Taking expectations of the pointwise concavity inequality proves the claim. Finally, for any $x>0$ the conditional probability of $BW^{-1/k}<x$ equals $e^{-(b/x)^k}>0$ for $b>0$, and equals one for $b=0$. Hence the essential infimum is zero.
\end{proof}
\begin{theorem}
For $0<\alpha<1$, inverted concavity also holds whenever
\[
 |\beta|\le \frac{\tan(\pi\alpha/6)}{\tan(\pi\alpha/2)}.
\]
\end{theorem}
\begin{proof}
First consider the folded shifted Cauchy law. For $x>0$, its density is
\[
 h_m(x)=\frac1\pi\left[\frac1{1+(x-m)^2}+\frac1{1+(x+m)^2}\right].
\]
Set $z=x^2$, $A=1+m^2$. Combining the fractions gives $x^2h_m(x)=(2/\pi)R(z)$, where
\[
 R(z)=\frac{z(z+A)}{D(z)},\qquad D(z)=z^2+2(1-m^2)z+A^2.
\]
The denominator is the product $[1+(x-m)^2][1+(x+m)^2]>0$. The quotient rule gives
\begin{align*}
 D(z)^2R'(z)&=(2z+A)D(z)-z(z+A)[2z+2(1-m^2)]\\
 &=(1-3m^2)z^2+2A^2z+A^3.
\end{align*}
Since $x\mapsto x^2$ is increasing for $x>0$, the density criterion for inverted concavity is equivalent to $R'(z)\ge0$ for all $z>0$. If $m^2\le1/3$, all coefficients of the numerator are nonnegative. If $m^2>1/3$, the negative leading coefficient makes the numerator negative for sufficiently large $z$. Thus the folded shifted Cauchy law is inverted concave exactly when $|m|\le1/\sqrt3$.

Next take the positive stable $T$ from the symmetric case, independent of $C$. Its Laplace transform extends to $\Re s>0$ as $\E e^{-sT}=e^{-s^\alpha}$ with the principal complex power: both sides are holomorphic there and agree on the positive real axis, so the identity theorem applies. Conditioning on $T$ therefore gives, for $t\ne0$,
\[
 \E e^{itT(C+m)}=\E e^{-T(|t|-imt)}=\exp[-(|t|-imt)^\alpha].
\]
The identity also holds at zero by continuity. Put $\gamma=\arctan m\in(-\pi/2,\pi/2)$. In polar form,
\begin{align*}
 (|t|-imt)^\alpha
 &=|t|^\alpha(1+m^2)^{\alpha/2}e^{-i\alpha\gamma\operatorname{sgn}(t)}\\
 &=|t|^\alpha L[1-i\tan(\alpha\gamma)\operatorname{sgn}(t)],
\end{align*}
where $L=(1+m^2)^{\alpha/2}\cos(\alpha\gamma)>0$. Hence $L^{-1/\alpha}T(C+m)$ has characteristic function \eqref{cf} with
\[
 \beta=\frac{\tan(\alpha\arctan m)}{\tan(\pi\alpha/2)}.
\]
The right-hand side is continuous and strictly increasing in $m$, and maps $[-1/\sqrt3,1/\sqrt3]$ onto the interval with endpoints $\pm\tan(\pi\alpha/6)/\tan(\pi\alpha/2)$, because $\arctan(1/\sqrt3)=\pi/6$. Thus every $\beta$ in the stated region is realized by such an $m$. Conditioning on $T$ preserves inverted concavity of $|C+m|$, as does the positive rescaling by $L^{-1/\alpha}$. The essential infimum remains zero since the shifted Cauchy density is positive everywhere and $T$ is finite and positive almost surely. This establishes the sufficient region; the necessity established above concerns only the folded shifted Cauchy law, not the stable mixture.
\end{proof}
\section{Refining weights}
\begin{proposition}
For any strictly stable law \eqref{cf} with $0<\alpha<1$, if $a_i=\sum_j b_{ij}$ with all weights nonnegative, then
\[
\sum_i a_i|X_i|\st\sum_{i,j} b_{ij}|X_{ij}|,
\]
where the variables in each sum are independent copies of the same stable law.
\end{proposition}
\begin{proof}
Write $a_i=\sum_j b_{ij}$. With independent copies of $X$, the triangle inequality and strict stability yield
\[
 \sum_j b_{ij}|X_{ij}|\ge\left|\sum_j b_{ij}X_{ij}\right|
 \overset d=\left(\sum_j b_{ij}^\alpha\right)^{1/\alpha}|X|
 \ge a_i|X|.
\]
The final inequality follows pointwise from subadditivity of the power $\alpha$. The first and last comparisons together with the equality in distribution imply the claimed blockwise stochastic order. Thus each block dominates $a_i|X|$ in usual stochastic order. Independent blocks can be summed by closure under convolution. In particular the fully concentrated vector is always stochastically minimal, although general majorization need not imply the same ordering. Note that $(1/2,1/2)$ is not a refinement of $(1/4,3/4)$: no partition of its coordinates has sums $3/4$ and $1/4$.
\end{proof}
\section{Discussion}
The negative result exploits the behavior of standard strictly stable laws near index one. In the parametrization used by Chen et al., skewness tending to zero can coexist with a nonzero limiting Cauchy location. Taking absolute values destroys the location invariance that would hold for ordinary sums with equal total weights. By Theorem 1 of \citet{chen}, the counterexamples also fail inverted concavity, answering the corresponding general question about absolute stable laws in their Section 5. The counterexample does not determine the full region of parameters satisfying (SD), nor does it settle the separate question for skewed index-one laws. The positive results establish explicit subclasses, while the refinement result shows that optimality of full concentration is strictly weaker than a universal majorization ranking.
\section*{Formal verification}
The analytic counterexample (with the equivalent permuted weights $(3/4,1/4)$) and its transfer to stable laws have been checked in Lean version 4.37.0-rc1 using Mathlib, in the accompanying file \texttt{AbsoluteStable\_Complete\_v2.lean}. The final theorem, \texttt{conjecture\_is\_false\_given\_classical\_laws}, was accepted with only the standard axioms \texttt{propext}, \texttt{Classical.choice} and \texttt{Quot.sound}, and without \texttt{sorryAx}. The two distribution-theoretic hypotheses are (i) existence, for each $m>0$ and each sequence $\alpha_n\to1$ from below, of probability laws whose characteristic functions eventually equal
\[
 e^{-it}\exp\{-|t/m|^{\alpha_n}[1-im\operatorname{sgn}(t)]\},
\]
which are the laws of $X_{\alpha_n}/m-1$ by \eqref{cf} and eventual admissibility of $\beta_{\alpha_n}$; and (ii) the characteristic function $e^{-|t|/m}$ of the concrete scaled Cauchy law $C/m$. These are explicit hypotheses, not additional Lean axioms. Thus the verification covers the counterexample argument conditional on these classical facts; it is not an unconditional formalization of all the distribution theory or of the positive results in this paper.

\section*{Declaration of generative AI and AI-assisted technologies in the writing process}
ChatGPT (OpenAI) was used to assist with mathematical exploration, the development of mathematical arguments, the preparation of Lean 4 formalizations, and the drafting and editing of the manuscript. Claude (Anthropic) was used for an additional mathematical review and numerical checks. The authors take full responsibility for the mathematical results and the final content of the manuscript. The scope and limitations of the formal verification are stated in the Formal verification section.
\end{document}